\documentclass[12pt]{amsart}
\usepackage[a4paper, total={148mm, 224mm}, centering]{geometry}
\numberwithin{equation}{section}

\usepackage[T1]{fontenc}
\usepackage{lmodern}
\usepackage{amsmath,amssymb,amsthm}
\usepackage{enumitem}
\usepackage{xurl}
\usepackage[hidelinks]{hyperref}
\usepackage[expansion=false]{microtype}

\newtheorem{theorem}{Theorem}[section]
\newtheorem{thmx}{Theorem}

\newtheorem{proposition}[theorem]{Proposition}
\newtheorem{lemma}[theorem]{Lemma}
\newtheorem{corollary}[theorem]{Corollary}
\theoremstyle{definition}
\newtheorem{definition}[theorem]{Definition}
\theoremstyle{remark}
\newtheorem{remark}[theorem]{Remark}

\newcommand\A{\mathbb{A}}
\renewcommand\P{\mathbb{P}}
\newcommand\C{\mathbb{C}}
\newcommand\Q{\mathbb{Q}}
\newcommand\R{\mathbb{R}}
\newcommand\Z{\mathbb{Z}}
\newcommand\B{\mathbb{B}}
\newcommand\sL{\mathcal{L}}
\newcommand\sO{\mathcal{O}}
\newcommand\sX{\mathcal{X}}
\newcommand\sph{\mathrm{sph}}

\DeclareMathOperator\Per{Per}
\DeclareMathOperator\Fix{Fix}
\DeclareMathOperator\Pic{Pic}
\DeclareMathOperator\Spec{Spec}
\DeclareMathOperator\Supp{Supp}
\DeclareMathOperator\trdeg{trdeg}
\DeclareMathOperator\Frac{Frac}

\title[Multiplier lengths and finitely generated fields]{Multiplier lengths of rational maps\\ and finitely generated fields}



\date{December 10, 2026}

\author{Geng-Rui Zhang}
\address{School of Mathematical Sciences, East China Normal University, Shanghai 200241, China}
\email{chibasei@163.com}

\begin{document}

\begin{abstract}
Let $f\in\C(z)$ be a rational map of degree at least two, and let $\rho_f(x)$ denote the multiplier of $f$ at a periodic point $x$. We prove that $f$ is exceptional if and only if there exist a subfield $H\subseteq\C$ finitely generated over $\Q$ and an integer $D\geq 1$ such that for all but finitely many periodic points $x$ of $f$, some positive integer $m=m(x)$ satisfies
\[
[H(\lvert\rho_f(x)\rvert^m):H]\leq D.
\]
This extends an earlier criterion for number fields $H$ and $D=1$. The proof combines Yuan--Zhang's relative equidistribution theorem with a plurisubharmonic submean inequality. As an application, we also obtain an analogous characterization of special regular polynomial skew products of $\A^2_{\C}$.
\end{abstract}

\maketitle
\tableofcontents

\section{Introduction}
\subsection{Multipliers, lengths, and exceptional maps}
Let $f\in\C(z)$ be a rational map of degree $d\geq2$. For an integer $n\geq0$, write $f^{\circ n}$ for the $n$-th iterate of $f$, with $f^{\circ0}=\operatorname{id}$. The set of periodic points of $f$ is
\[
\Per(f)=\left\lbrace x\in\P^1(\C)\colon f^{\circ n}(x)=x\text{ for some }n\geq1\right\rbrace.
\]
For $x\in\Per(f)$, let $n_f(x)\in\Z_{>0}$ denote the exact period of $x$ under $f$. The differential of $f^{\circ n_f(x)}$ at $x$ acts on the tangent line $T_x\P^1(\C)$ as multiplication by a complex scalar
\[
\rho_f(x)=d_x f^{\circ n_f(x)}\in\C,
\]
called the \emph{multiplier} of $f$ at $x$. We call its modulus $\lvert\rho_f(x)\rvert$ the \emph{length} of $f$ at $x$. The \emph{characteristic exponent} of $f$ at $x$ is
\[
\chi_f(x)=\frac{1}{n_f(x)}\log\lvert\rho_f(x)\rvert,
\]
with the convention $\log0=-\infty$. Multipliers, lengths, and characteristic exponents are constant along each periodic cycle and invariant under M\"obius conjugacy.

\medskip

In complex dynamics, the exceptional maps defined below are often regarded as special examples within the class of rational maps of degree $\geq2$. They are the rational maps related to algebraic groups.
\begin{definition}
Let $f\in\C(z)$ be a rational map of degree $d\geq2$. 
\begin{itemize}
\item The map $f$ is \emph{Latt\`es} if there exist an elliptic curve $E$ over $\C$, a group endomorphism $A:E\to E$, and a nonconstant morphism $\pi:E\to\P^1_\C$ such that
\[
f\circ\pi=\pi\circ A.
\]
We say that $f$ is \emph{flexible Latt\`es} if one can take $\deg\pi=2$ and $A=[n]$ for some $n\in\Z\setminus\{0,\pm1\}$. A Latt\`es map that is not flexible Latt\`es is called \emph{rigid Latt\`es}.
\item The map $f$ is \emph{of monomial type} if it is conjugate by a M\"obius transformation to $z^{\pm d}$ or $\pm T_d(z)$, where $T_d(z)$ is the \emph{normalized Chebyshev polynomial of degree $d$}, namely the unique monic polynomial $T_d\in\C[z]$ of degree $d$ satisfying
\[
T_d(z+z^{-1})=z^d+z^{-d}.
\]
\item The map $f$ is \emph{exceptional} if it is Latt\`es or of monomial type.
\end{itemize}
\end{definition}
Each of these notions depends only on the M\"obius conjugacy class of $f$. Moreover, $f$ is exceptional if and only if $f^{\circ k}$ is exceptional for some (equivalently, every) integer $k\geq 1$; see \cite[Chapter~6]{Silverman2007}, \cite{Mil06}, and \cite[\S~1.1]{JX23}.

\subsection{Milnor's conjecture and the main theorem}
A central rigidity question in complex dynamics is to what extent a rational map $f\in\C(z)$ of degree $d\geq 2$ is determined by its multipliers at periodic points, or even by their lengths.

Curt McMullen \cite{McM87} proved that, outside the flexible Latt\`es family, the multiplier
spectrum (the sequence of multisets of multipliers at fixed points of $f^{\circ n}$, counted with multiplicity, for $n\geq1$) determines the conjugacy class of a rational map up to finitely many choices. Zhuchao Ji and Junyi Xie extended this finiteness result to the length spectrum \cite[Theorem~1.5]{JX23}, and further proved that the multiplier spectrum morphism is generically injective on the moduli space of degree-$d$ rational maps \cite[Theorem~1.3]{JX25}. See also \cite{Hug24,PolyMulti,SmallPer}. In a different direction, Alexandre Eremenko and Sebastian van Strien \cite[Theorem~1]{EvS11} proved that if every repelling periodic point of $f$ has real multiplier, then $f$ is a Latt\`es map or its Julia set lies in a generalized circle.

Arithmetic restrictions on the field of definition of the multipliers also lead to rigidity. John Milnor \cite{Mil06} showed that every exceptional map $f\in\C(z)$ of degree $d\geq2$ has all its multipliers in the ring of integers $\sO_L$ of some imaginary quadratic number field $L$, and in fact in $\Z$ unless $f$ is rigid Latt\`es. He conjectured the converse when all multipliers lie in $\Z$ \cite[\S~5]{Mil06}. Ji and Xie established a stronger form of this conjecture.
\begin{theorem}[Ji--Xie, {\cite[Theorem~1.12]{JX23}}]\label{thm:jx}
Let $f\in\C(z)$ be a rational map of degree $d\geq2$. If there exists an imaginary quadratic number field $L$ such that $\rho_f(x)\in\sO_L$ for every $x\in\Per(f)$, then $f$ is exceptional.
\end{theorem}

Valentin Huguin \cite[Main Theorem]{Hug23} strengthened Theorem~\ref{thm:jx} by replacing $\sO_L$ with an arbitrary number field $E$. His proof combines arithmetic equidistribution with Anna Zdunik's work on characteristic exponents \cite{Zdu14}. In a joint work with Ji and Xie, we subsequently proved a further generalization involving only powers of lengths.

\begin{theorem}[{\cite[Theorem~1.5 and Remark~1.6]{JXZ26}}]\label{thm:jxz}
Let $f\in\C(z)$ be a rational map of degree $d\geq2$. Suppose that there exists a number field $E$ such that for all but finitely many $x\in\Per(f)$, there is a positive integer $m=m(x)$ with $\lvert\rho_f(x)\rvert^m\in E$. Then $f$ is exceptional.
\end{theorem}

We generalize Theorem~\ref{thm:jxz} to arbitrary finitely generated subfields $H\subseteq\C$, possibly of positive transcendence degree over $\Q$, and to extensions $H(\lvert\rho_f(x)\rvert^{m(x)})/H$ of uniformly bounded degree.
\begin{thmx}[Main theorem]\label{thm:m}
Let $f\in\C(z)$ be a rational map of degree $d\geq2$. Then the following statements are equivalent.
\begin{enumerate}
\item The map $f$ is exceptional.
\item There exist a subfield $H\subseteq\C$ finitely generated over $\Q$ and an integer $D\geq1$ such that for all but finitely many $x\in\Per(f)$, there is a positive integer $m=m(x)$ satisfying
\[
[H(\lvert\rho_f(x)\rvert^m):H]\leq D.
\]
\end{enumerate}
\end{thmx}
\begin{remark}
Enlarging $H$ to contain the finitely many lengths at the omitted periodic points shows that Theorem~\ref{thm:m}(2) is equivalent to the following:
\begin{enumerate}
\item[(2)$'$] There exist a subfield $H\subseteq\C$ finitely generated over $\Q$ and an integer $D\geq1$ such that for every $x\in\Per(f)$, there is a positive integer $m=m(x)$ satisfying
\[
[H(\lvert\rho_f(x)\rvert^m):H]\leq D.
\]
\end{enumerate}
\end{remark}

The proof of Theorem~\ref{thm:m} does not rely directly on Theorem~\ref{thm:jxz}. Moreover, Theorem~\ref{thm:m} immediately yields a new proof of \cite[Theorem~1.4]{JXZ26}, which answers a strengthened version of a question raised by Alon Levy and Thomas Tucker; see \cite[\S~1.3 and \S~1.4.2]{JXZ26}.
\begin{corollary}[{\cite[Theorem~1.4]{JXZ26}}]
Let $f\in\C(z)$ be a non-exceptional rational map of degree $d\geq 2$. Then the $\Q$-vector space
\[
\operatorname{Span}_{\Q}\left\lbrace\chi_f(x)\colon x\in\Per(f),\ \rho_f(x)\neq0\right\rbrace\subseteq\R
\]
has infinite dimension.
\end{corollary}
\begin{proof}
Assume, for contradiction, that this space is finite-dimensional, with a $\Q$-basis $\alpha_1,\ldots,\alpha_s\in\R$ ($s\in\Z_{\geq0}$). Set $H=\Q(e^{\alpha_1},\ldots,e^{\alpha_s})\subseteq\C$, which is finitely generated over $\Q$. Let $x\in\Per(f)$ be arbitrary. If $\rho_f(x)=0$, then $\lvert\rho_f(x)\rvert=0\in H$. If $\rho_f(x)\neq 0$, write $\chi_f(x)=\sum_{j=1}^s (a_j/m)\alpha_j$ with $a_1,\ldots,a_s\in\Z$ and $m\in\Z_{>0}$; then
\[
\lvert\rho_f(x)\rvert^m=\prod_{j=1}^s (e^{\alpha_j})^{n_f(x)a_j}\in H.
\]
Thus, condition (2) of Theorem~\ref{thm:m} holds for $(f,H,D=1)$. By Theorem~\ref{thm:m}, $f$ is exceptional, a contradiction.
\end{proof}

\subsection{An analogue for regular polynomial skew products}
A \emph{regular polynomial skew product} of degree $d\geq2$ is a polynomial map
\[
g:\A^2_{\C}\to\A^2_{\C},\ g(z,w)=(p(z),q(z,w)),
\]
that extends to an endomorphism of $\P^2_{\C}$ of algebraic degree $d$. Such maps preserve the pencil of vertical lines and have been studied extensively in higher-dimensional complex dynamics since the work of Mattias Jonsson \cite{Jon99}.

Write $\Per(g)$ for the set of $g$-periodic points in $\A^2(\C)$. For $\alpha\in\Per(g)$ of exact period $n_g(\alpha)$, the two eigenvalues (counted with multiplicity) of the differential $d_\alpha g^{\circ n_g(\alpha)}$ are called the \emph{multipliers} of $g$ at $\alpha$, and their product
\[
J_g(\alpha)=\det d_\alpha g^{\circ n_g(\alpha)}\in\C
\]
is called the \emph{multiplier determinant} of $g$ at $\alpha$.

Define the \emph{Dickson polynomials} $D_n(X,A)\in\Z[X,A]$ ($n\geq0$) recursively by $D_0(X,A)=2$, $D_1(X,A)=X$, and
\[
D_{n+1}(X,A)=XD_n(X,A)-AD_{n-1}(X,A),\quad n\geq1.
\]
An induction on $n$ shows
\[
D_n(u+v,uv)=u^n+v^n\quad\text{in }\Z[u,v],\quad n\geq0.
\]
In particular, $D_n(X,1)=T_n(X)$ for every integer $n\geq2$.

Following \cite{Zyg26}, we call a regular polynomial skew product $g$ of degree $d\geq2$ \emph{special} if an affine change of coordinates of the form
\[
\Phi(z,w)=(az+b,cw+ez+h),\quad a,b,c,e,h\in\C,\quad ac\neq0,
\]
conjugates $g$ either to a split product
\[
(P(z),Q(w)),\quad \text{where }P(z)\in\{z^d,\pm T_d(z)\}\text{ and }Q(w)\in\{w^d,\pm T_d(w)\},
\]
or to a Dickson skew product
\[
(z^d,D_d(w,\zeta z^k)),\quad \text{where }\zeta^{d-1}=1\text{ and }k\in\{1,2\}.
\]

Yugang Zhang \cite[Theorem~1.5]{Zyg26} characterized special regular polynomial skew products by their multipliers.
\begin{theorem}[Zhang]\label{thm:zyg}
Let $g$ be a regular polynomial skew product of $\A^2_\C$ of degree $d\geq2$. Then the following statements are equivalent.
\begin{enumerate}
\item The map $g$ is special.
\item All multipliers of $g$ lie in a fixed number field $E$.
\end{enumerate}
\end{theorem}
Zhang also showed that $g$ is special if and only if it is semiconjugate to an affine self-map in skew product form of a two-dimensional connected commutative algebraic group, in the sense of \cite{Zyg26}.

Combining Theorem~\ref{thm:m} with \cite[Theorem~3.1]{Zyg26} yields an analogous characterization in terms of $\lvert J_g(\alpha)\rvert$ over finitely generated fields.
\begin{thmx}\label{thm:s}
Let $g$ be a regular polynomial skew product of $\A^2_\C$ of degree $d\geq2$. Then the following statements are equivalent.
\begin{enumerate}
\item The map $g$ is special.
\item There exist a subfield $H\subseteq\C$ finitely generated over $\Q$, an integer $D\geq1$, and a proper Zariski-closed subset $\Omega\subsetneq\A^2_\C$ such that for every $\alpha\in\Per(g)\setminus\Omega(\C)$, there is a positive integer $m=m(\alpha)$ satisfying
\[
[H(\lvert J_g(\alpha)\rvert^m):H]\leq D.
\]
\end{enumerate}
\end{thmx}

\subsection{Idea of the proof}
We first recall the notion of Lyapunov exponents. Let $f\in\C(z)$ be a rational map of degree $d\geq2$. Let $\mu_f$ denote the \emph{unique measure of maximal entropy} of $f$ on $\P^1(\C)$; see \cite{Lyubich83,FLM83,Mane83}. The \emph{Lyapunov exponent} of $f$ is
\[
\sL(f)=\int_{\P^1(\C)}\log\|d_z f\|_{\sph}\,d\mu_f(z),
\]
where $\|\cdot\|_{\sph}$ denotes the norm for the spherical metric on $\P^1(\C)$, and $\log\|d_z f\|_{\sph}\in L^1(\mu_f)$. It is well known that
\[
\frac{\log d}{2}\leq\sL(f)<\infty,
\]
with equality $\sL(f)=(\log d)/2$ if and only if $f$ is Latt\`es; see \cite{Zdu90,Zdu14}. Since $(\P^1(\C),f,\mu_f)$ is ergodic \cite{Lyubich83}, the Birkhoff ergodic theorem and the chain rule give
\begin{equation}\label{eq:ly}
\lim_{k\to\infty}\frac{1}{k}\log\|d_z f^{\circ k}\|_{\sph}=\sL(f)\quad\text{for $\mu_f$-almost every }z\in\P^1(\C).
\end{equation}

We now outline the proof of Theorem~\ref{thm:m}.

In Theorem~\ref{thm:m}, the implication (1) $\Rightarrow$ (2) follows from Milnor's computations \cite{Mil06}, which imply that $\lvert\rho_f(x)\rvert^2\in\Z_{\geq 0}$ for all $x\in\Per(f)$ whenever $f$ is exceptional.

Now consider the converse (2) $\Rightarrow$ (1). Let $H\subseteq\C$ be a finitely generated subfield and $D\geq 1$ an integer such that (2) holds for $(f,H,D)$, and assume for contradiction that $f$ is not exceptional. By \cite{Zdu14,Hug23}, there exists a sequence $(x_n)_{n=1}^{\infty}$ of distinct periodic points of $f$ whose characteristic exponents converge to a finite limit $a>\sL(f)$.

Enlarge $H$ to a finitely generated field $F\subseteq\C$ of transcendence degree $r\geq 1$ that is stable under complex conjugation $\tau$ and contains the coefficients of $f$, and set $K=F\cap\overline{\Q}$. We construct a normal projective $K$-variety $Y$ with function field $K(Y)=F$, and choose a nonempty smooth affine open subset $V\subseteq Y$ over which $f$ and $\tau(f)$ spread out to two families $u_1,u_2$ of degree-$d$ rational maps. The inclusion $K(Y)=F\subseteq\C$ defines a point $s_0\in V(\C)$ at which $u_1$ and $u_2$ specialize to $f$ and $\tau(f)$. By pulling back the canonical adelic line bundle of a product of flexible Latt\`es maps, we construct a nef adelic line bundle $\overline{M}$ on $Y$ whose canonical measure $\mu_{\overline{M}}$ at a chosen archimedean place has a smooth strictly positive density on $V(\C)$; see Proposition~\ref{prop:a}(1). This yields a submean inequality at $s_0$ for plurisubharmonic functions on $V(\C)$; see Proposition~\ref{prop:a}(2). Combining this submean inequality and \eqref{eq:ly} with the relative equidistribution theorem \cite[Theorem~5.4.6]{YZ26} of Xinyi Yuan and Shou-Wu Zhang (see Proposition~\ref{prop:equid}), we prove that
\[
\lim_{n\to\infty}\frac{1}{[F(x_n):F]}\sum_{\sigma:F(x_n)\hookrightarrow\C}\max\{0,\chi_f(\sigma(x_n))-\sL(f)\}=0,
\]
where the sum ranges over all $F$-embeddings; see Proposition~\ref{prop:e}. This limit replaces the Galois equidistribution over number fields used in \cite{Hug23,JXZ26}.

For all sufficiently large $n$, there is an integer $m_n\geq 1$ such that
\[
[H(\lvert\rho_f(x_n)\rvert^{m_n}):H]\leq D.
\]
Hence, at least a proportion $1/D$ of the $F$-embeddings $F(x_n,\tau(x_n))\hookrightarrow\C$ fix $\lvert\rho_f(x_n)\rvert^{2m_n}$. Together with Proposition~\ref{prop:e} applied to $f$ and $\tau(f)$, this contradicts $\lim_{n\to\infty}\chi_f(x_n)=a>\sL(f)$.

In fact, the proof shows that for each non-exceptional $f$, there is a constant $\varepsilon_f=(a-\sL(f))/2>0$ depending only on $f$, where $a=a_f>\sL(f)$ is the limit obtained above using \cite{Zdu14,Hug23}, such that
\[
\mathcal{P}_f=\{x\in\Per(f)\colon\chi_f(x)>\sL(f)+\varepsilon_f\}
\]
is infinite, and condition (2) cannot hold even when restricted to $\mathcal{P}_f$.
\subsection*{Organization}
In \S~\ref{sec:b}, we construct an arithmetic model of the finitely generated field and a nef adelic line bundle on it, and establish a relative equidistribution result for periodic points. In \S~\ref{sec:p}, we prove Proposition~\ref{prop:e} and deduce Theorem~\ref{thm:m}. In \S~\ref{sec:a}, we prove Theorem~\ref{thm:s}.

\section{Arithmetic models and relative equidistribution}\label{sec:b}
Throughout this section, fix a rational map $f\in\C(z)$ of degree $d\geq2$ and a subfield $H\subseteq\C$ finitely generated over $\Q$. Write $\tau:\C\to\C$ for complex conjugation (extended to $\P^1(\C)$ by $\tau(\infty)=\infty$) and $\overline{\Q}$ for the algebraic closure of $\Q$ in $\C$.

\subsection{A model of the finitely generated field}
Choose a finitely generated subfield $F\subseteq\C$ such that
\[
H\subseteq F,\quad \tau(F)=F,\quad \sqrt{-1}\in F,\quad f,\tau(f)\in F(z),\quad r:=\trdeg_{\Q}F\geq1.
\]
Here $\tau(f)$ denotes the rational map obtained by applying $\tau$ to the coefficients of $f$. Set
\[
K=F\cap\overline{\Q},\quad u_1=f,\quad u_2=\tau(f).
\]
Since $F$ is finitely generated over $\Q$, the field $K$ is a number field containing $\sqrt{-1}$, and $K$ is algebraically closed in $F$. Let $v_0$ be the complex archimedean place of $K$ induced by the inclusion $K\subseteq\C$. All complex analytic spaces and archimedean canonical measures below are taken with respect to $v_0$.

Write $\overline{F}$ for the algebraic closure of $F$ in $\C$. Since each $u_i\in F(z)$ has degree $d\geq 2$, we have $\Per(u_i)\subseteq\P^1(\overline{F})$ for $i\in\{1,2\}$.

Pick a transcendence basis $t_1,\ldots,t_r$ of $F/K$, and set
\[
P=(\P^1_K)^r,
\]
with function field $K(t_1,\ldots,t_r)$, where $t_j$ is an affine coordinate on the $j$-th factor $\P^1_K$ for $1\leq j\leq r$. Since $F/K(t_1,\ldots,t_r)$ is a finite extension, the normalization
\[
\psi:Y\to P
\]
of $P$ in $F$ is a finite morphism, and $Y$ is a normal projective $K$-variety with function field $K(Y)=F$. Because $K$ is algebraically closed in $F$, the variety $Y$ is geometrically integral over $K$. The inclusion $F\subseteq\C$ extends $K\subseteq\C$ and determines a $K$-morphism
\[
\Spec\C\to\Spec F\to Y,
\]
which defines a point $s_0\in Y(\C)$. Since this morphism factors through the generic point $\Spec F\to Y$, we have $s_0\notin Z(\C)$ for every proper Zariski-closed $K$-subset $Z\subsetneq Y$.

Write
\[
f(z)=\frac{a_d z^d+\cdots+a_0}{b_d z^d+\cdots+b_0},
\]
where $a_d,\ldots,a_0,b_d,\ldots,b_0\in F$. Let
\[
R=\operatorname{Res}\left(\sum_{i=0}^d a_i X_0^i X_1^{d-i},\sum_{j=0}^d b_j X_0^j X_1^{d-j}\right)
\]
be the homogeneous resultant of the numerator and denominator. Because $\deg f=d$, we have $R\in F^\times$. The complex conjugate $\tau(R)\in F^{\times}$ is the corresponding resultant for $\tau(f)$.

Since $\operatorname{char}K=0$, the smooth locus of $Y$ is nonempty and Zariski open, so we may choose a nonempty smooth affine open subset $V=\Spec A\subseteq Y$ such that
\[
a_i,\tau(a_i),b_i,\tau(b_i)\in A\quad(0\leq i\leq d)\quad\text{and}\quad R,\tau(R)\in A^\times.
\]
Then $\Frac A=F$, and $s_0\in V(\C)$ because $Y\setminus V$ is a proper Zariski-closed $K$-subset of $Y$. Define
\[
\sX=\P^1_V=V\times_K\P^1_K,
\]
with projection $\pi:\sX\to V$. Since $R,\tau(R)\in A^\times$, each rational map $u_i$ ($i\in\{1,2\}$) extends to a $V$-endomorphism
\[
u_i:\sX\to\sX,
\]
still denoted by $u_i$. The fiber morphism $u_{i,s}:\P^1_{\C}\to\P^1_{\C}$ has degree $d$ for every $s\in V(\C)$. At the point $s_0$, we have $u_{1,s_0}=f$ and $u_{2,s_0}=\tau(f)$. We will shrink $V$ to a smaller nonempty affine open subset in Proposition~\ref{prop:a}.

\subsection{An adelic polarization of the base}
We follow \cite{YZ26} for adelic line bundles, their positivity, and arithmetic intersection theory. We use additive notation for tensor products of line bundles.

By pulling back the canonical adelic line bundle of a product of flexible Latt\`es maps, we construct a nef adelic line bundle $\overline{M}$ on $Y$ satisfying the Moriwaki condition. Its canonical measure $\mu_{\overline{M}}$ at $v_0$ has a smooth strictly positive density on a nonempty Zariski-open subset.
\begin{proposition}\label{prop:a}
After replacing $V$ with a smaller nonempty affine open subset, there exists a nef adelic line bundle $\overline{M}$ on $Y$, with ample underlying line bundle $M$, satisfying
\[
\overline{M}^{r+1}=0\quad\text{and}\quad B:=\deg(M^r)>0,
\]
such that the following two properties hold.
\begin{enumerate}
\item Let
\[
\mu_{\overline{M}}=B^{-1}c_1(\overline{M})^r
\]
be the canonical probability measure on $Y(\C)$. Then the restriction of $\mu_{\overline{M}}$ to $V(\C)$ is induced by a smooth strictly positive $(r,r)$-form on $V(\C)$, and $\mu_{\overline{M}}(V(\C))=1$.
\item For every open neighborhood $W$ of $s_0$ in $V(\C)$, there exists a nonnegative function $\varphi\in C_c^\infty(W)$ with $\int_{W}\varphi\,d\mu_{\overline{M}}=1$ such that
\[
v(s_0)\leq\int_{W}\varphi(s)v(s)\,d\mu_{\overline{M}}(s)
\]
for every plurisubharmonic function $v$ on $W$ with $v(s_0)>-\infty$.
\end{enumerate}
\end{proposition}
\begin{proof}
(1) Let $E_0\subseteq\P^2$ be the elliptic curve over $\Q$ with affine equation $y^2=x^3-x$ and origin at infinity, and let
\[
q:E_0\to\P^1=E_0/\{\pm1\}
\]
be the quotient by $(x,y)\mapsto(x,-y)$. The group endomorphism $[2]:E_0\to E_0$ descends to a flexible Latt\`es map $\ell:\P^1\to\P^1$ of degree $4$, satisfying $q\circ[2]=\ell\circ q$. A direct calculation shows that
\[
\ell(z)=\frac{(z^2+1)^2}{4z(z^2-1)}.
\]

On $P=(\P^1_K)^r$, define the ample line bundle
\[
M_P=\sum_{j=1}^r\operatorname{pr}_j^*\sO_{\P^1_K}(1),
\]
where $\operatorname{pr}_j:P\to\P^1_K$ denotes the $j$-th projection ($1\leq j\leq r$). Consider the product endomorphism
\[
S=(\ell,\ldots,\ell):P\to P,
\]
which has degree $4^r$ and satisfies $S^*M_P\simeq 4M_P$. By \cite[Theorem~6.1.1]{YZ26}, there is a canonical nef adelic line bundle $\overline{M_P}$ on $P$ with underlying line bundle $M_P$ satisfying
\[
S^*\overline{M_P}\simeq 4\overline{M_P}.
\]
By the projection formula \cite[Proposition~4.1.2]{YZ26}, we have
\[
4^{r+1}\overline{M_P}^{r+1}=(S^*\overline{M_P})^{r+1}=(\deg S)\overline{M_P}^{r+1}=4^r\overline{M_P}^{r+1},
\]
which implies $\overline{M_P}^{r+1}=0$. Now set
\[
\overline{M}=\psi^*\overline{M_P}.
\]
Since $\psi:Y\to P$ is finite of degree $e:=\deg\psi\geq 1$, the adelic line bundle $\overline{M}$ is nef on $Y$ with ample underlying line bundle $M=\psi^*M_P$. The projection formula again gives
\[
\overline{M}^{r+1}=e\,\overline{M_P}^{r+1}=0\quad\text{and}\quad B=\deg(M^r)=e\deg(M_P^r)=e(r!)>0.
\]

For the Latt\`es map $\ell$, the measure of maximal entropy $\mu_\ell$ is the pushforward of the normalized Haar measure on the complex torus $E_0(\C)$ under $q$; see \cite{Zdu90} and \cite[\S~7]{Mil06}. Thus, $\mu_\ell$ is absolutely continuous with respect to the normalized Fubini--Study measure on the Riemann sphere $\P^1(\C)$, and it has a smooth strictly positive density outside the branch values $\{0,\pm1,\infty\}$ of $q$. By the construction of canonical measures on $P=(\P^1_K)^r$, expanding the $r$-th wedge power of $c_1(\overline{M_P})=\sum_{j=1}^r\operatorname{pr}_j^*\mu_{\ell}$ gives
\[
c_1(\overline{M_P})^r=r!\,\mu_{\ell}^{\otimes r},
\]
and the projection formula for $c_1(\overline{M})^r=c_1(\psi^*\overline{M_P})^r$ shows
\[
\psi_*\mu_{\overline{M}}=B^{-1}\psi_*c_1(\overline{M})^r=B^{-1}e\,c_1(\overline{M_P})^r=\mu_{\ell}^{\otimes r}.
\]

Replacing $V$ by a smaller nonempty affine open subset, we may assume that $V$ is contained in the \'etale locus of $\psi$ and disjoint from $\bigcup_{j=1}^r(\operatorname{pr}_j\circ\psi)^{-1}(\{0,\pm 1,\infty\})$. The open subset $V$ is still smooth with $s_0\in V(\C)$. On $V(\C)$, the morphism $\psi$ is a local biholomorphism into $(\P^1(\C)\setminus\{0,\pm 1,\infty\})^r$, so $\mu_{\overline{M}}|_{V(\C)}=e^{-1}\psi^*(\mu_{\ell}^{\otimes r})$ is induced by a smooth strictly positive $(r,r)$-form on $V(\C)$.

Set $Z=Y\setminus V$, which is a proper Zariski-closed subset of $Y$. Since $\psi$ is finite, $\psi(Z)$ is a proper Zariski-closed subset of $P$, so $\psi(Z)(\C)$ is a proper complex analytic subset of $P(\C)$ and has measure zero for the product of normalized Fubini--Study measures. By absolute continuity of $\mu_{\ell}^{\otimes r}$, we obtain $\mu_{\ell}^{\otimes r}(\psi(Z)(\C))=0$. Therefore,
\[
0\leq\mu_{\overline{M}}(Z(\C))\leq\mu_{\overline{M}}(\psi^{-1}(\psi(Z))(\C))=(\psi_*\mu_{\overline{M}})(\psi(Z)(\C))=\mu_{\ell}^{\otimes r}(\psi(Z)(\C))=0.
\]
Hence $\mu_{\overline{M}}(Z(\C))=0$ and $\mu_{\overline{M}}(V(\C))=1$.

\medskip

(2) Let $W$ be an open neighborhood of $s_0$ in $V(\C)$. Choose an open neighborhood $U$ of $s_0$ with $\overline{U}\subseteq W$ and a holomorphic coordinate chart
\[
w=(w_1,\ldots,w_r):U\to\B_{\C^r}(0,1)
\]
such that $w(s_0)=0$, where $\B_{\C^r}(0,1)$ is the open unit ball in $\C^r$. By part~(1), in these coordinates we may write
\[
d\mu_{\overline{M}}=\theta(w)\,d\mathrm{vol}(w)\quad\text{on }U,
\]
where $\theta$ is a smooth strictly positive function on $U$ and $d\mathrm{vol}$ denotes the standard Lebesgue measure on $\C^r\simeq\R^{2r}$. Identify $U$ with $\B_{\C^r}(0,1)$ via $w$, and fix a nonnegative radial function $\kappa\in C_c^{\infty}(U)$ satisfying
\[
\int_U\kappa(w)\,d\mathrm{vol}(w)=1.
\]
Set $\varphi=\kappa/\theta$ on $U$, and extend $\varphi$ by zero to $W$. Since $\theta>0$ is smooth on $U$ and $\Supp\kappa$ is a compact subset of $U$, we have $\varphi\in C_c^{\infty}(W)$, $\varphi\geq 0$, and $\int_W\varphi\,d\mu_{\overline{M}}=1$.

Now let $v$ be a plurisubharmonic function on $W$ with $v(s_0)>-\infty$. Since $U$ is connected, the function $v$ is locally integrable on $U$. Then integrating the spherical submean inequality for plurisubharmonic functions at $0$ against the radial weight $\kappa$ shows
\[
v(s_0)\leq\int_U\kappa(w)v(w)\,d\mathrm{vol}(w)=\int_{W}\varphi(s)v(s)\,d\mu_{\overline{M}}(s);
\]
see \cite[Chapter~I, \S~5]{Dem12}.
\end{proof}

\subsection{Canonical adelic line bundles and equidistribution}\label{sec:equid}
From now on, fix $V=\Spec A$ and $\overline{M}$ as in Proposition~\ref{prop:a}; we also view $\overline{M}$ as a nef adelic line bundle on $V$ by restriction. The line bundle $L=\sO_{\P^1_V}(1)$ is relatively ample for $\pi:\sX=\P^1_V\to V$, and each $V$-endomorphism $u_i:\sX\to\sX$ ($i\in\{1,2\}$) satisfies $u_i^*L\simeq dL$. By \cite[Theorem~6.1.1]{YZ26}, there exists a canonical nef adelic line bundle $\overline{L}_i$ on $\sX$ with underlying line bundle $L$ such that
\[
u_i^*\overline{L}_i\simeq d\overline{L}_i,\quad i\in\{1,2\}.
\]
Because Tate's limiting construction in \cite[Theorem~6.1.1]{YZ26} commutes with restriction to fibers, for every $s\in V(\C)$ we have
\begin{equation}\label{eq:f}
c_1(\overline{L}_i|_{\pi^{-1}(s)})=\mu_{u_{i,s}}
\end{equation}
as Borel probability measures on $\P^1(\C)$; see \cite[\S~6.1]{YZ26} and \cite[\S~3.5]{Yua08}. For $i\in\{1,2\}$, define the positive Radon measure
\[
\mu_i=\frac{c_1(\overline{L}_i)\wedge\pi^*c_1(\overline{M})^r}{B}=c_1(\overline{L}_i)\wedge\pi^*\mu_{\overline{M}}
\]
on $\sX(\C)$. The next lemma shows how $\mu_i$ disintegrates along the fibers of $\pi$.

\begin{lemma}\label{lem:dis}
Fix $i\in\{1,2\}$, and let $\Psi:\sX(\C)\to\C$ be a continuous function. Then the fiberwise integral
\[
b_{\Psi}^i:V(\C)\to\C,\ s\mapsto\int_{\P^1(\C)}\Psi(s,z)\,d\mu_{u_{i,s}}(z),
\]
is continuous on $V(\C)$. If $\Psi\in C_c^0(\sX(\C))$, then
\begin{equation}\label{eq:dis}
\int_{\sX(\C)}\Psi\,d\mu_i=\int_{V(\C)}b_{\Psi}^i(s)\,d\mu_{\overline{M}}(s).
\end{equation}
In particular, $\mu_i$ is a probability measure on $\sX(\C)$.
\end{lemma}
\begin{proof}
To check continuity of $b_{\Psi}^i$ near a given point $s_1\in V(\C)$, we may multiply $\Psi$ by $\xi\circ\pi$ for a compactly supported continuous function $\xi\in C_c^0(V(\C))$ equal to $1$ on a neighborhood of $s_1$. Thus, it suffices to consider $\Psi\in C_c^0(\sX(\C))$.

Using a smooth partition of unity on $\sX(\C)$ and uniform approximation by smooth functions supported in a fixed compact set, we may assume that $\Psi$ is smooth with $\Supp\Psi\subseteq U_1\times U_2$, where $U_1\subseteq V(\C)$ is biholomorphic to $\B_{\C^r}(0,1)$, $U_2\subseteq\P^1(\C)$ is biholomorphic to $\B_{\C}(0,1)$, and $L$ is trivial on $U_1\times U_2$. The trivialization of $L$ on $U_1\times U_2$ gives a continuous plurisubharmonic local potential $w$ of $\overline{L}_i$ on $U_1\times U_2$ such that $c_1(\overline{L}_i)=dd^c w$, where $dd^c=(\sqrt{-1}/\pi)\partial\overline{\partial}$. By \eqref{eq:f} and integration by parts,
\[
b_{\Psi}^i(s)=\int_{U_2}w(s,z)\,(dd^c)_z\Psi(s,z),\quad s\in U_1,
\]
where $(dd^c)_z=(\sqrt{-1}/\pi)\partial_z\overline{\partial}_z$. Since $w$ is continuous and $(dd^c)_z\Psi$ is smooth with compact support in $U_1\times U_2$, the function $b_{\Psi}^i$ is continuous on $U_1$. Furthermore, since $\mu_{\overline{M}}|_{V(\C)}$ is a smooth $(r,r)$-form on $V(\C)$ by Proposition~\ref{prop:a}(1), only the part $(dd^c)_z\Psi$ contributes to $dd^c\Psi\wedge\pi^*\mu_{\overline{M}}$. Integration by parts and Fubini's theorem imply
\begin{align*}
\int_{\sX(\C)}\Psi\,d\mu_i&=\int_{U_1\times U_2}w\,dd^c\Psi\wedge\pi^*\mu_{\overline{M}}\\
&=\int_{U_1}\left(\int_{U_2}w(s,z)\,(dd^c)_z\Psi(s,z)\right)d\mu_{\overline{M}}(s)=\int_{V(\C)}b_{\Psi}^i(s)\,d\mu_{\overline{M}}(s).
\end{align*}

Finally, choose an increasing sequence of nonnegative functions $\Psi_k\in C_c^0(\sX(\C))$ converging pointwise to $1$. By \eqref{eq:dis} for each $\Psi_k$ and the monotone convergence theorem, we obtain $\mu_i(\sX(\C))=\mu_{\overline{M}}(V(\C))=1$.
\end{proof}

We now associate a probability measure on $\sX(\C)$ to each periodic point on the generic fiber $\P^1_F\to\Spec F$ of $\pi:\sX\to V$. Fix $i\in\{1,2\}$ and a $u_i$-periodic point $y\in\P^1(\overline{F})$. View $y$ as a closed point of $\P^1_F$ with residue field $F(y)$, where $F(\infty)=F$. Let $\Delta(y)\subseteq\sX$ be the Zariski closure of $y$ in $\sX$, endowed with the reduced structure. Because $\pi:\sX\to V$ is proper, the restriction $\pi|_{\Delta(y)}:\Delta(y)\to V$ is proper. Set $l=n_{u_i}(y)$. Then $y$ lies in the closed fixed-point locus
\[
\Fix(u_i^{\circ l})=\{(s,z)\in\sX\colon u_i^{\circ l}(s,z)=(s,z)\},
\]
and hence $\Delta(y)\subseteq\Fix(u_i^{\circ l})$. Since $R,\tau(R)\in A^\times$, over every $s\in V(\C)$ the fiber of $\Fix(u_i^{\circ l})$ consists of fixed points of the degree-$d^l$ endomorphism $u_{i,s}^{\circ l}$, so it contains at most $d^l+1$ distinct points. Thus $\pi|_{\Delta(y)}$ is proper and quasi-finite, hence finite. Its degree equals $k=[F(y):F]$, the degree of its generic fiber.

Define the measure
\[
\eta_y=\frac{\delta_{\Delta(y)}\wedge\pi^*c_1(\overline{M})^r}{kB}=\frac{1}{k}\delta_{\Delta(y)}\wedge\pi^*\mu_{\overline{M}},
\]
where $\delta_{\Delta(y)}$ denotes the current of integration along $\Delta(y)(\C)$. Let $Z_y\subsetneq V$ be the branch locus of the finite morphism $\pi|_{\Delta(y)}:\Delta(y)\to V$, which is a proper closed subset of $V$. Then $\mu_{\overline{M}}(Z_y(\C))=0$ by Proposition~\ref{prop:a}(1). Over $(V\setminus Z_y)(\C)$, write
\[
y_1(s),\ldots,y_k(s),\quad s\in(V\setminus Z_y)(\C),
\]
for the $k$ distinct local sheets of $\Delta(y)(\C)\to V(\C)$. For every $\Psi\in C_c^0(\sX(\C))$, the measure $\eta_y$ satisfies
\begin{equation}\label{eq:sheet}
\int_{\sX(\C)}\Psi\,d\eta_y=\int_{(V\setminus Z_y)(\C)}\frac{1}{k}\sum_{j=1}^k\Psi(s,y_j(s))\,d\mu_{\overline{M}}(s).
\end{equation}
In particular, $\eta_y$ is a Borel probability measure on $\sX(\C)$.

Next, we show that for any sequence of pairwise distinct $u_i$-periodic points, the orbit-averaged measures converge weakly to $\mu_i$.
\begin{proposition}\label{prop:equid}
Fix $i\in\{1,2\}$, and let $(x_n)_{n=1}^{\infty}\subseteq\P^1(\overline{F})$ be a sequence of pairwise distinct $u_i$-periodic points. For $n\geq 1$, set $l_n=n_{u_i}(x_n)$, and define
\[
\nu_n=\frac{1}{l_n}\sum_{j=0}^{l_n-1}\eta_{u_i^{\circ j}(x_n)}.
\]
Then $\nu_n$ converges weakly to $\mu_i$ on $\sX(\C)$ as $n\to\infty$.
\end{proposition}
\begin{proof}
Because the points $x_n$ are pairwise distinct, we have $\lim_{n\to\infty}l_n=\infty$.

Suppose, for contradiction, that $\nu_n$ fails to converge weakly to $\mu_i$. After passing to a subsequence, $(l_n)_{n=1}^\infty$ is strictly increasing, and we have
\[
\left\lvert\int_{\sX(\C)}\Psi\,d\nu_n-\int_{\sX(\C)}\Psi\,d\mu_i\right\rvert\geq\varepsilon,\quad n\geq1
\]
for some $\Psi\in C_c^0(\sX(\C))$ and $\varepsilon>0$. For each $n\geq1$, by the triangle inequality we can take an integer $0\leq j_n\leq l_n-1$ such that
\begin{equation}\label{eq:ynote}
\left\lvert\int_{\sX(\C)}\Psi\,d\eta_{u_i^{\circ j_n}(x_n)}-\int_{\sX(\C)}\Psi\,d\mu_i\right\rvert\geq\varepsilon.
\end{equation}
Set $y_n=u_i^{\circ j_n}(x_n)$. Since the exact periods of the $y_n$ are pairwise distinct, $(y_n)_{n=1}^{\infty}$ is a generic sequence in $\P^1_F$.

By Proposition~\ref{prop:a}, the nef adelic line bundle $\overline{M}\in\widehat{\Pic}(V/\Z)_{\mathrm{nef}}$ satisfies the Moriwaki condition in \cite[Theorem~5.4.6]{YZ26}. Since each $y_n$ and the generic fiber $\P^1_F$ are $u_i$-periodic, their Moriwaki heights with respect to $\overline{L}_i$ satisfy
\[
h^{\overline{M}}_{\overline{L}_i}(y_n)=0=h^{\overline{M}}_{\overline{L}_i}(\P^1_F);
\]
see \cite[\S~5.3.3 and Proposition~6.1.4(3)]{YZ26}. Applying Yuan--Zhang's relative equidistribution theorem \cite[Theorem~5.4.6]{YZ26} to the flat projective morphism $\pi:\sX\to V$, the nef adelic line bundles $\overline{M}\in\widehat{\Pic}(V/\Z)_{\mathrm{nef}}$ and $\overline{L}_i\in\widehat{\Pic}(\sX/\Z)_{\mathrm{nef}}$, and the generic sequence $(y_n)_{n=1}^{\infty}\subseteq\P^1(\overline{F})$, we obtain $\eta_{y_n}\to\mu_i$ weakly as $n\to\infty$, contradicting \eqref{eq:ynote}. Therefore, $\nu_n\to\mu_i$ weakly as $n\to\infty$.
\end{proof}

\section{Proof of the main theorem}\label{sec:p}
In this section, we prove Theorem~\ref{thm:m}. The main ingredient is Proposition~\ref{prop:e}, which shows that the average excess of characteristic exponents above $\sL(f)$ over $F$-embeddings tends to zero. Write $\log^+t=\log\max\{1,t\}$ for $t\geq0$.

Using the notation of \S~\ref{sec:b}, for every finite extension $E/F$ inside $\overline{F}$, let $\Sigma(E)$ denote the set of field embeddings $\sigma:E\hookrightarrow\C$ fixing $F$ pointwise (extended to $\P^1(E)$ by $\sigma(\infty)=\infty$). Since $\operatorname{char}F=0$, we have $\#\Sigma(E)=[E:F]$, and every $\sigma\in\Sigma(E)$ extends to exactly $[E':E]$ embeddings in $\Sigma(E')$ for any finite extension $E'/E$ in $\overline{F}$.

\begin{proposition}\label{prop:e}	
Let $f\in\C(z)$ have degree $d\geq2$, and let $H\subseteq\C$ be a subfield finitely generated over $\Q$. We use the notation of \S~\ref{sec:b} for $(f,H)$. Fix $i\in\{1,2\}$, and let $(y_n)_{n=1}^{\infty}\subseteq\P^1(\overline{F})$ be a sequence of pairwise distinct $u_i$-periodic points. Then
\[
\lim_{n\to\infty}\frac{1}{[F(y_n):F]}\sum_{\sigma\in\Sigma(F(y_n))}\max\{0,\chi_{u_i}(\sigma(y_n))-\sL(f)\}=0.
\]
\end{proposition}
\begin{proof}
Write $u=u_i$ for simplicity, and set $c=\sL(f)$. For each $n\geq 1$, set
\[
l_n=n_u(y_n),\quad k_n=[F(y_n):F],\quad\lambda_n=\rho_u(y_n).
\]
Because $n_u(\sigma(y_n))=l_n$ and $\rho_u(\sigma(y_n))=\sigma(\lambda_n)$ for each $\sigma\in\Sigma(F(y_n))$, we have
\[
\frac{1}{k_n}\sum_{\sigma\in\Sigma(F(y_n))}\max\{0,\chi_u(\sigma(y_n))-c\}=\frac{1}{l_n k_n}\sum_{\sigma\in\Sigma(F(y_n))}\log^+\left(e^{-l_n c}\lvert\sigma(\lambda_n)\rvert\right)
\]
for $n\geq1$. Since complex conjugation preserves Lyapunov exponents,
\begin{equation}\label{eq:cLy}
c=\sL(f)=\sL(\tau(f))=\sL(u).
\end{equation}
Here we identify $u$ with $u_{s_0}$ by abuse of notation.

\medskip

\noindent\textbf{Step I. Construct a sequence of plurisubharmonic functions.}

By averaging over the local sheets, we construct a sequence $(v_n)_{n=1}^\infty$ of nonnegative plurisubharmonic functions on $V(\C)$ satisfying
\[
v_n(s_0)=\frac{1}{l_n k_n}\sum_{\sigma\in\Sigma(F(y_n))}\log^+\left(e^{-l_n c}|\sigma(\lambda_n)|\right),\quad n\geq 1.
\]

Fix $n\geq1$. As in \S~\ref{sec:equid}, let $\Delta(y_n)\subseteq\sX$ be the reduced Zariski closure of the closed point $y_n\in\P^1_F$, let $\iota_n:\Delta(y_n)\hookrightarrow\sX$ be the closed immersion, and let $Z_{y_n}\subsetneq V$ be the branch locus of the finite morphism $\pi|_{\Delta(y_n)}:\Delta(y_n)\to V$ of degree $k_n$. Write
\[
z_1(s),\ldots,z_{k_n}(s),\quad s\in(V\setminus Z_{y_n})(\C),
\]
for the $k_n$ local sheets of $\Delta(y_n)(\C)\to V(\C)$.

Because $\pi|_{\Delta(y_n)}:\Delta(y_n)\to V=\Spec A$ is finite and $\Delta(y_n)$ is integral,
\[
\Delta(y_n)=\Spec A_n
\]
is affine, where $A_n$ is an integral domain finite over $A$ with fraction field $F(y_n)$. The two $V$-morphisms $u^{\circ l_n}\circ\iota_n$ and $\iota_n$ agree at the generic point $y_n\in\Delta(y_n)$; since $\Delta(y_n)$ is reduced and $\sX$ is separated over $V$, we have $u^{\circ l_n}\circ\iota_n=\iota_n$ on $\Delta(y_n)$. Pulling back the relative differential $du^{\circ l_n}:T_{\sX/V}\to (u^{\circ l_n})^*T_{\sX/V}$ along $\iota_n$ gives an $\sO_{\Delta(y_n)}$-module endomorphism
\[
\delta_n:\iota_n^*T_{\sX/V}\to\iota_n^*(u^{\circ l_n})^*T_{\sX/V}\simeq\iota_n^*T_{\sX/V}.
\]
Since $\iota_n^*T_{\sX/V}$ is an invertible sheaf on $\Delta(y_n)=\Spec A_n$, there is a unique regular function $\Lambda_n\in A_n$ such that
\[
\delta_n=\Lambda_n\operatorname{id}.
\]
Under the inclusion $A_n\subseteq F(y_n)$, this element $\Lambda_n$ coincides with $\lambda_n=\rho_u(y_n)$.

For $1\leq a\leq k_n$ and $s\in(V\setminus Z_{y_n})(\C)$, let
\[
\lambda_{n,a}(s)=d_{z_a(s)}u_s^{\circ l_n}=\Lambda_n(s,z_a(s))
\]
be the scalar by which $d_{z_a(s)}u_s^{\circ l_n}$ acts on $T_{z_a(s)}\P^1(\C)$. On every simply connected open subset of $(V\setminus Z_{y_n})(\C)$, the sheets $z_a(s)$ can be chosen holomorphically, so each map $s\mapsto\lambda_{n,a}(s)=\Lambda_n(s,z_a(s))$ is holomorphic, as $\Lambda_n\in A_n$ is regular on $\Delta(y_n)$. Define $v_n$ on $(V\setminus Z_{y_n})(\C)$ by
\[
v_n(s)=\frac{1}{k_n l_n}\sum_{a=1}^{k_n}\log^+\left(e^{-l_n c}\lvert\lambda_{n,a}(s)\rvert\right)=\frac{1}{k_n l_n}\sum_{a=1}^{k_n}\max\{0,\log\lvert\lambda_{n,a}(s)\rvert-l_n c\}.
\]
Since the sum is symmetric in the local sheets, $v_n$ is well-defined on $(V\setminus Z_{y_n})(\C)$. Being plurisubharmonic on every simply connected open subset, the function $v_n$ is plurisubharmonic on $(V\setminus Z_{y_n})(\C)$. By the construction of $s_0$, we have $s_0\notin Z_{y_n}(\C)$, and the fiber of $\Delta(y_n)(\C)$ over $s_0$ consists of the points $(s_0,\sigma(y_n))$ for $\sigma\in\Sigma(F(y_n))$. Hence
\[
v_n(s_0)=\frac{1}{k_nl_n}\sum_{\sigma\in\Sigma(F(y_n))}\log^+\left(e^{-l_n c}\lvert\sigma(\lambda_n)\rvert\right)\geq0.
\]

We now extend $v_n$ to a plurisubharmonic function on $V(\C)$. For every nonempty compact subset $C\subseteq V(\C)$, define
\[
M_C=\max_{s\in C,\,z\in\P^1(\C)}\|d_z u_s\|_{\sph}<\infty.
\]
By the chain rule, for every $1\leq a\leq k_n$ and every nonempty compact subset $C\subseteq V(\C)$ we have
\[
\lvert\lambda_{n,a}(s)\rvert\leq M_C^{l_n},\quad s\in C\setminus Z_{y_n}(\C).
\]
Hence $0\leq v_n(s)\leq\log^+(e^{-c}M_C)$ on $C\setminus Z_{y_n}(\C)$, so $v_n$ is locally bounded above near $Z_{y_n}(\C)$. Since $Z_{y_n}(\C)$ is a proper complex analytic subset of the complex manifold $V(\C)$, the removable singularities theorem for plurisubharmonic functions \cite[Chapter~I, Theorem~5.24]{Dem12} yields a unique plurisubharmonic extension of $v_n$ to all of $V(\C)$, which we still denote by $v_n$.

\medskip

\noindent\textbf{Step II. Apply the submean inequality and relative equidistribution.}

We bound $v_n$ from above using a sequence $(G_m)_{m=1}^\infty$ of auxiliary continuous functions on $\sX(\C)$, and then deduce $\lim_{n\to\infty}v_n(s_0)=0$ from Proposition~\ref{prop:a}(2), Lemma~\ref{lem:dis}, and Proposition~\ref{prop:equid}.

For each integer $m\geq1$, define a continuous nonnegative function on $\sX(\C)$ by
\[
G_m(s,z)=\frac{1}{m}\log^+\left(e^{-mc}\|d_z u_s^{\circ m}\|_{\sph}\right)=\max\left\lbrace0,\frac{1}{m}\log\|d_z u_s^{\circ m}\|_{\sph}-c\right\rbrace.
\]
Fix integers $m,n\geq 1$. For each index $1\leq a\leq k_n$, by the chain rule and the identity $u_s^{\circ l_n}(z_a(s))=z_a(s)$, we obtain
\[
\prod_{j=0}^{l_n-1}\|d_{u_s^{\circ j}(z_a(s))}u_s^{\circ m}\|_{\sph}=\|d_{z_a(s)}u_s^{\circ l_n}\|_{\sph}^m=\lvert\lambda_{n,a}(s)\rvert^m,\quad s\in(V\setminus Z_{y_n})(\C).
\]
Applying $\log^+(ut)\leq\log^+u+\log^+t$ ($u,t\geq0$) and summing over $1\leq a \leq k_n$, we deduce
\begin{equation}\label{eq:vnGm}
v_n(s)\leq\frac{1}{k_nl_n}\sum_{a=1}^{k_n}\sum_{j=0}^{l_n-1}G_m(s,u_s^{\circ j}(z_a(s))),\quad s\in(V\setminus Z_{y_n})(\C).
\end{equation}

Fix $n\geq 1$ and $0\leq j\leq l_n-1$. Since $u^{\circ l_n}$ restricts to the identity on both $\Delta(y_n)$ and $\Delta(u^{\circ j}(y_n))$, the $V$-morphism $u^{\circ j}:\Delta(y_n)\to\Delta(u^{\circ j}(y_n))$ is an isomorphism with inverse $u^{\circ(l_n-j)}$. In particular, $\pi|_{\Delta(u^{\circ j}(y_n))}$ has the same degree $k_n$ and the same branch locus $Z_{y_n}$ as $\pi|_{\Delta(y_n)}$, and its local sheets over $(V\setminus Z_{y_n})(\C)$ are
\begin{equation}\label{eq:jsheet}
u_s^{\circ j}(z_1(s)),\ldots,u_s^{\circ j}(z_{k_n}(s)),\quad s\in(V\setminus Z_{y_n})(\C).
\end{equation}
Define the orbit-averaged Borel probability measure
\[
\nu_n=\frac{1}{l_n}\sum_{j=0}^{l_n-1}\eta_{u^{\circ j}(y_n)}
\]
on $\sX(\C)$.

Now let $W$ be an arbitrary open neighborhood of $s_0$ in $V(\C)$, and choose $\varphi\in C_c^{\infty}(W)$ as in Proposition~\ref{prop:a}(2), extended by zero to $V(\C)$. Then $(\varphi\circ\pi)G_m\in C_c^0(\sX(\C))$ for every $m\geq 1$. Since $v_n(s_0)\geq 0>-\infty$ and $\mu_{\overline{M}}(Z_{y_n}(\C))=0$, combining Proposition~\ref{prop:a}(2), \eqref{eq:vnGm}, \eqref{eq:jsheet}, and \eqref{eq:sheet} yields
\begin{align*}
0\leq v_n(s_0)&\leq\int_W\varphi v_n\,d\mu_{\overline{M}}\\
&=\int_{(V\setminus Z_{y_n})(\C)}\frac{1}{k_n l_n}\varphi(s)\sum_{a=1}^{k_n}\log^+\left(e^{-l_n c}\lvert\lambda_{n,a}(s)\rvert\right)\,d\mu_{\overline{M}}(s)\\
&\leq\int_{(V\setminus Z_{y_n})(\C)}\frac{1}{k_n l_n}\varphi(s)\sum_{a=1}^{k_n}\sum_{j=0}^{l_n-1}G_m(s,u_s^{\circ j}(z_a(s)))\,d\mu_{\overline{M}}(s)\\
&=\frac{1}{l_n}\sum_{j=0}^{l_n-1}\int_{\sX(\C)}(\varphi\circ\pi)G_m\,d\eta_{u^{\circ j}(y_n)}\\
&=\int_{\sX(\C)}(\varphi\circ\pi)G_m\,d\nu_n
\end{align*}
for all $m,n\geq 1$. By Proposition~\ref{prop:equid}, $\nu_n\to\mu_i$ weakly as $n\to\infty$. Thus, letting $n\to\infty$ yields
\begin{equation}\label{eq:vnsup}
0\leq\liminf_{n\to\infty}v_n(s_0)\leq\limsup_{n\to\infty}v_n(s_0)\leq\int_{\sX(\C)}(\varphi\circ\pi)G_m\,d\mu_i,\quad m\geq1.
\end{equation}

For each $m\geq1$, set
\[
b_m(s)=b_{G_m}^i(s)=\int_{\P^1(\C)}G_m(s,z)\,d\mu_{u_s}(z),\quad s\in V(\C).
\]
By Lemma~\ref{lem:dis}, $b_m$ is continuous on $V(\C)$. Since $\int_W\varphi\,d\mu_{\overline{M}}=1$, applying \eqref{eq:dis} to \eqref{eq:vnsup} implies
\[
0\leq\liminf_{n\to\infty}v_n(s_0)\leq\limsup_{n\to\infty}v_n(s_0)\leq\int_W\varphi(s)b_m(s)\,d\mu_{\overline{M}}(s)\leq\sup_{s\in W}b_m(s).
\]
Shrinking the neighborhood $W$ to $s_0$, by the continuity of $b_m$ at $s_0$ we obtain
\begin{equation}\label{eq:limBm}
0\leq\liminf_{n\to\infty}v_n(s_0)\leq\limsup_{n\to\infty}v_n(s_0)\leq b_m(s_0),\quad m\geq1.
\end{equation}

Finally, \eqref{eq:ly} and \eqref{eq:cLy} imply that
\[
\lim_{m\to\infty}G_m(s_0,z)=0\quad\text{for $\mu_{u_{s_0}}$-almost every }z\in\P^1(\C).
\]
For each $m\geq1$, the chain rule shows that the function $G_m(s_0,\cdot)$ satisfies the uniform bound
\[
0\leq G_m(s_0,z)\leq\log^+\left(e^{-c}M_{\{s_0\}}\right)<\infty,\quad z\in\P^1(\C).
\]
The dominated convergence theorem then implies
\[
\lim_{m\to\infty}b_m(s_0)=\lim_{m\to\infty}\int_{\P^1(\C)}G_m(s_0,z)\,d\mu_{u_{s_0}}(z)=0.
\]
Letting $m\to\infty$ in \eqref{eq:limBm} yields
\[
\lim_{n\to\infty}v_n(s_0)=0.
\]
This completes the proof.
\end{proof}

We now prove Theorem~\ref{thm:m}.

\begin{proof}[Proof of Theorem~\ref{thm:m}]
(1) $\Rightarrow$ (2). Suppose that $f$ is exceptional. By the computations in \cite[Corollary~3.9 and Lemma~5.6]{Mil06} (see also \cite[Proposition~4]{Hug23}), there exists an imaginary quadratic number field $L$ such that $\rho_f(x)\in\sO_L$ for every $x\in\Per(f)$. Then
\[
\lvert\rho_f(x)\rvert^2=\rho_f(x)\tau(\rho_f(x))\in\Z_{\geq 0}
\]
for all $x\in\Per(f)$, so condition (2) holds with $H=\Q$, $D=1$, and $m(x)=2$.

\medskip

(2) $\Rightarrow$ (1). Suppose that there exist a subfield $H\subseteq\C$ finitely generated over $\Q$, an integer $D\geq 1$, and a finite subset $\Omega\subseteq\Per(f)$ such that for every $x\in\Per(f)\setminus\Omega$, some positive integer $m=m(x)$ satisfies
\[
[H(\lvert\rho_f(x)\rvert^m):H]\leq D.
\]
We use the notation and constructions of \S~\ref{sec:b} for the pair $(f,H)$.

Assume, for contradiction, that $f$ is not exceptional. By \cite[Theorem~7 and Lemma~9]{Hug23} (see also \cite{Zdu14}), there exists a sequence $(x_n)_{n=1}^{\infty}\subseteq\Per(f)$ of pairwise distinct $f$-periodic points such that the limit
\[
a=\lim_{n\to\infty}\chi_f(x_n)
\]
exists, is finite, and satisfies
\[
a>c:=\sL(f).
\]
After discarding finitely many initial terms, we may assume that
\[
x_n\notin\Omega\quad\text{and}\quad\chi_f(x_n)>c
\]
for every $n\geq1$. Since $c>(\log d)/2>0$, we have $\lvert\rho_f(x_n)\rvert>1$ for every $n\geq1$.

For $n\geq 1$, set
\[
l_n=n_f(x_n),\quad m_n=m(x_n),\quad x_{1,n}=x_n,\quad x_{2,n}=\tau(x_n).
\]
Then $(x_{1,n})_{n=1}^{\infty}$ and $(x_{2,n})_{n=1}^{\infty}$ are sequences of pairwise distinct periodic points in $\P^1(\overline{F})$ for $u_1$ and $u_2$, respectively. Fix $n\geq1$. For $i\in\{1,2\}$, define
\[
F_{i,n}=F(x_{i,n}),\quad k_{i,n}=[F_{i,n}:F],\quad \lambda_{i,n}=\rho_{u_i}(x_{i,n})\in F_{i,n}.
\]
Since $\tau\circ u_1=u_2\circ\tau$, the $u_2$-periodic point $x_{2,n}=\tau(x_n)$ satisfies $n_{u_2}(x_{2,n})=l_n$ and $\lambda_{2,n}=\tau(\lambda_{1,n})$. Let
\[
E_n=F_{1,n}F_{2,n}\subseteq\overline{F}
\]
be the compositum, and set
\[
t_n=(\lambda_{1,n}\lambda_{2,n})^{m_n}=\lvert\rho_f(x_n)\rvert^{2m_n}\in E_n.
\]
Because $t_n=(\lvert\rho_f(x_n)\rvert^{m_n})^2\in F(\lvert\rho_f(x_n)\rvert^{m_n})$ and $H\subseteq F$, we have
\[
[F(t_n):F]\leq[F(\lvert\rho_f(x_n)\rvert^{m_n}):F]\leq[H(\lvert\rho_f(x_n)\rvert^{m_n}):H]\leq D.
\]

Define
\[
\Sigma_n=\{\sigma\in\Sigma(E_n)\colon\sigma(t_n)=t_n\}.
\]
The elements of $\Sigma_n$ are precisely the embeddings $E_n\hookrightarrow\C$ extending the inclusion $F(t_n)\subseteq\C$, so $\#\Sigma_n=[E_n:F(t_n)]$. Therefore,
\[
\frac{\#\Sigma_n}{\#\Sigma(E_n)}=\frac{[E_n:F(t_n)]}{[E_n:F]}=\frac{1}{[F(t_n):F]}\geq\frac{1}{D}.
\]
For every $\sigma\in\Sigma_n$, applying $\sigma$ to $t_n=(\lambda_{1,n}\lambda_{2,n})^{m_n}$ and taking absolute values yield
\[
\lvert\sigma(\lambda_{1,n})\rvert^{m_n}\lvert\sigma(\lambda_{2,n})\rvert^{m_n}=\lvert\sigma(t_n)\rvert=t_n=\lvert\rho_f(x_n)\rvert^{2m_n}>0;
\]
hence $\lvert\sigma(\lambda_{1,n})\rvert\,\lvert\sigma(\lambda_{2,n})\rvert=\lvert\rho_f(x_n)\rvert^2$. Taking logarithms, we deduce
\[
\frac{1}{l_n}\sum_{i=1}^2\log^+\left(e^{-l_n c}\lvert\sigma(\lambda_{i,n})\rvert\right)\geq\frac{1}{l_n}\log\left(e^{-2l_n c}\lvert\rho_f(x_n)\rvert^2\right)=2(\chi_f(x_n)-c),\quad \sigma\in\Sigma_n.
\]
Since each embedding in $\Sigma(F_{i,n})$ extends to exactly $[E_n:F_{i,n}]=\#\Sigma(E_n)/k_{i,n}$ embeddings in $\Sigma(E_n)$ and $\chi_f(x_n)-c>0$, we obtain
\begin{align*}
\sum_{i=1}^2\frac{1}{l_nk_{i,n}}\sum_{\sigma\in\Sigma(F_{i,n})}\log^+\left(e^{-l_n c}\lvert\sigma(\lambda_{i,n})\rvert\right)&=\frac{1}{l_n\#\Sigma(E_n)}\sum_{\sigma\in\Sigma(E_n)}\sum_{i=1}^2\log^+\left(e^{-l_n c}\lvert\sigma(\lambda_{i,n})\rvert\right)\\
&\geq\frac{1}{l_n\#\Sigma(E_n)}\sum_{\sigma\in\Sigma_n}\sum_{i=1}^2\log^+\left(e^{-l_n c}\lvert\sigma(\lambda_{i,n})\rvert\right)\\
&\geq2\frac{\#\Sigma_n}{\#\Sigma(E_n)}(\chi_f(x_n)-c)\\
&\geq\frac{2}{D}(\chi_f(x_n)-c).
\end{align*}

Applying Proposition~\ref{prop:e} to $(x_{i,n})_{n=1}^{\infty}$ for $u_i$ ($i\in\{1,2\}$) and letting $n\to\infty$, we obtain
\[
0\geq\frac{2(a-c)}{D}>0,
\]
a contradiction. We conclude that $f$ is exceptional.
\end{proof}

\section{Regular polynomial skew products}\label{sec:a}
We now deduce Theorem~\ref{thm:s} by applying Theorem~\ref{thm:m} to the base polynomial $p$ and to the return polynomials along periodic fibers, and then using Zhang's characterization \cite[Theorem~3.1]{Zyg26}.

\begin{proof}[Proof of Theorem~\ref{thm:s}]

(1) $\Rightarrow$ (2). Suppose that $g$ is special. By Theorem~\ref{thm:zyg}, all multipliers of $g$ lie in a fixed number field $E$. Set $H=E\tau(E)$. Then $H$ is a number field (hence finitely generated over $\Q$) containing $\lvert\lambda\rvert^2=\lambda\tau(\lambda)$ for every multiplier $\lambda$ of $g$. Consequently, $\lvert J_g(\alpha)\rvert^2\in H$ for every $\alpha\in\Per(g)$. So condition (2) holds with $H=E\tau(E)$, $D=1$, $\Omega=\emptyset$, and $m(\alpha)=2$ for all $\alpha\in\Per(g)$. In fact, all multipliers of a special skew product are integers; see \cite[\S~3.3]{Zyg26} and \cite{Mil06}.

\medskip

(2) $\Rightarrow$ (1). Suppose that $H\subseteq\C$ is a subfield finitely generated over $\Q$, $D\geq 1$ is an integer, and $\Omega\subsetneq\A^2_{\C}$ is a proper Zariski-closed subset such that for every $\alpha\in\Per(g)\setminus\Omega(\C)$, some positive integer $m=m(\alpha)$ satisfies
\[
[H(\lvert J_g(\alpha)\rvert^m):H]\leq D.
\]

Write
\[
g(z,w)=(p(z),q(z,w)).
\]
Since $g$ extends to an endomorphism of $\P^2_\C$ of algebraic degree $d\geq2$, it is easy to show that $\deg p=d$, and that $q$ is of the form
\[
q(z,w)=cw^d+\sum_{j=0}^{d-1}a_j(z)w^j,\quad c\in\C^\times,\quad a_0,\ldots,a_{d-1}\in\C[z].
\]
Note that $\deg a_j\leq d-j$ for $0\leq j\leq d-1$. Write $q_z(w)=q(z,w)$ for each $z\in\C$. View all one-variable polynomials as endomorphisms of $\P^1_{\C}$.

For a finite periodic point $x\in\Per(p)\cap\C$ of exact period $r_x=n_p(x)$, define the return polynomial
\[
Q_x=q_{p^{\circ(r_x-1)}(x)}\circ\cdots\circ q_x\in\C[w].
\]
Since each $q_z\in\C[w]$ has leading term $cw^d$ with $c\neq0$, we have $\deg Q_x=d^{r_x}\geq 2$ and
\[
g^{\circ r_x}(x,w)=(x,Q_x(w)).
\]
Let $y\in\Per(Q_x)\cap\C$ have exact $Q_x$-period $k_y=n_{Q_x}(y)$. Observe that the $g$-periodic point $(x,y)$ has exact $g$-period $r_x k_y$. A direct calculation shows that the Jacobian matrix of $g^{\circ r_x k_y}$ at $(x,y)$ is lower triangular, with diagonal entries
\[
\rho_p(x)^{k_y}\quad\text{and}\quad\rho_{Q_x}(y).
\]
Thus, we have
\begin{equation}\label{eq:sk}
J_g(x,y)=\rho_p(x)^{k_y}\rho_{Q_x}(y).
\end{equation}

Define
\[
\Omega_{1,1}=\left\lbrace x\in\Per(p)\cap\C\colon\{x\}\times\A^1_\C\subseteq\Omega\right\rbrace.
\]
Since $\Omega\subsetneq\A^2_\C$ has only finitely many irreducible components, each of dimension at most one, the set $\Omega_{1,1}$ is finite. The set of superattracting periodic points of $p$
\[
\Omega_{1,2}=\left\lbrace x\in\Per(p)\colon\rho_p(x)=0\right\rbrace
\]
contains $\infty$ and is finite (as every superattracting cycle contains a critical point).

Fix an arbitrary $x\in\Per(p)\setminus(\Omega_{1,1}\cup\Omega_{1,2})$, and set
\[
\Omega_{2,x}=\{y\in\Per(Q_x)\cap\C\colon(x,y)\in\Omega(\C)\}.
\]
Because $\{x\}\times\A^1_{\C}\not\subseteq\Omega$, the subset $\Omega_{2,x}\subseteq\Per(Q_x)\cap\C$ is finite. The field
\[
H_x=H(\lvert\rho_p(x)\rvert)
\]
is finitely generated over $\Q$.

For every $y\in\Per(Q_x)\setminus(\Omega_{2,x}\cup\{\infty\})$, the point $(x,y)$ lies in $\Per(g)\setminus\Omega(\C)$. Since $\rho_p(x)\neq 0$ (so $\lvert\rho_p(x)\rvert\in H_x^\times$), condition (2) and \eqref{eq:sk} yield an integer $m\geq 1$ depending on $x$ and $y$ such that
\[
[H_x(\lvert\rho_{Q_x}(y)\rvert^m):H_x]\leq D.
\]
Since $\Omega_{2,x}\cup\{\infty\}$ is finite, applying Theorem~\ref{thm:m} to $Q_x$ with the field $H_x$ shows that $Q_x$ is exceptional. Since every Latt\`es map has Julia set $\P^1(\C)$ whereas a polynomial has compact Julia set in $\C$, the polynomial $Q_x$ is of monomial type. As $Q_x$ is a polynomial, it is affinely conjugate to $w^{\deg Q_x}$ or $\pm T_{\deg Q_x}(w)$.

Because $\deg Q_x\geq2$, the set $\Per(Q_x)$ is infinite. We may pick a point $y_0\in\Per(Q_x)\setminus\Omega_{2,x}$ with $\rho_{Q_x}(y_0)\neq0$, as $Q_x$ has only finitely many superattracting periodic points. In particular, $y_0\neq\infty$.

Since $Q_x$ is exceptional and $\rho_{Q_x}(y_0)\neq0$, we have
\begin{equation}\label{eq:y0}
\lvert\rho_{Q_x}(y_0)\rvert^2\in\Z_{>0};
\end{equation}
see \cite[Proposition~4]{Hug23} and \cite{Mil06}. Set $k_0=n_{Q_x}(y_0)$. By condition (2) together with \eqref{eq:sk} and \eqref{eq:y0}, there is an integer $m_0\geq1$ such that
\[
[H(\lvert\rho_p(x)\rvert^{2k_0m_0}):H]\leq D.
\]
Because $x\in\Per(p)\setminus(\Omega_{1,1}\cup\Omega_{1,2})$ is arbitrary and $\Omega_{1,1}\cup\Omega_{1,2}$ is finite, applying Theorem~\ref{thm:m} to $p$ with the field $H$ implies that $p$ is an exceptional polynomial. As above, $p$ is affinely conjugate to $z^d$ or $\pm T_d(z)$.

We have shown that $p$, as well as $Q_x$ for every $x\in\Per(p)\setminus(\Omega_{1,1}\cup\Omega_{1,2})$, is an exceptional polynomial (and hence a special one-variable polynomial in the sense of \cite{Zyg26}). Since $\Per(p)\setminus(\Omega_{1,1}\cup\Omega_{1,2})$ is infinite, \cite[Theorem~3.1]{Zyg26} implies that $g$ is special.
\end{proof}

\subsection*{Acknowledgment}
The program started from a question of the author's PhD advisor, Junyi Xie, in 2023. The author is grateful to him for the constant support.

\subsection*{AI Disclosure}
All new mathematical ideas and results in this paper are developed by the author. AI tools were used solely for English-language polishing and preliminary proofreading.

\end{document}